\documentclass[a4paper]{amsart}

\usepackage[utf8]{inputenc}
\usepackage[T1]{fontenc}
\usepackage[english]{babel}
\usepackage{babelbib}
\usepackage{enumerate}
\usepackage{url}
\usepackage{amssymb}
\usepackage{dirtytalk}
\usepackage{todonotes} 
\usepackage{microtype}
\usepackage{scalerel}
\usepackage{fullpage}
\usepackage{mathtools}

\usepackage[hypertexnames=false,backref=page,
 	pdfpagemode=UseNone,
 	breaklinks=true,
 	extension=pdf,
 	colorlinks=true,
 	linkcolor=blue,
 	citecolor=red,
 	urlcolor=blue,
 ]{hyperref} 
\usepackage{cleveref} 
\usepackage{color}

\usepackage{tikz}
\usepackage{tikz-cd}

\usetikzlibrary{matrix}
\usetikzlibrary{arrows}

\usepackage{graphicx}
\usepackage{mathrsfs}

\newcommand{\bbG}{\mathbb{G}}

\newcommand{\bbP}{\mathbb{P}}
\newcommand{\bbQ}{\mathbb{Q}}
\newcommand{\bbR}{\mathbb{R}}

\newcommand{\bbZ}{\mathbb{Z}}

\renewcommand{\epsilon}{\varepsilon}

\makeatletter
\newcommand{\vast}{\bBigg@{4}}
\newcommand{\Vast}{\bBigg@{5}}

\makeatother

\DeclareMathOperator{\spec}{Spec}

\DeclarePairedDelimiter\norm{\lVert}{\rVert}%

\theoremstyle{plain}

\newtheorem{theorem}{Theorem}

\newtheorem{corollary}[theorem]{Corollary}

\newtheorem{conjecture}[theorem]{Conjecture}

\theoremstyle{definition}

\AddToHook{env/remark/begin}{\crefalias{theorem}{remark}}
\AddToHook{env/notation/begin}{\crefalias{theorem}{notation}}
\AddToHook{env/example/begin}{\crefalias{theorem}{example}}
\AddToHook{env/definition/begin}{\crefalias{theorem}{definition}}
\AddToHook{env/fact/begin}{\crefalias{theorem}{fact}}
\AddToHook{env/claim/begin}{\crefalias{theorem}{claim}}
\AddToHook{env/proposition/begin}{\crefalias{theorem}{proposition}}
\AddToHook{env/corollary/begin}{\crefalias{theorem}{corollary}}
\AddToHook{env/lemma/begin}{\crefalias{theorem}{lemma}}
\AddToHook{env/conjecture/begin}{\crefalias{theorem}{conjecture}}

\begin{document}

\title{From polynomial abc to Campana's Orbifold Mordell Conjecture}

\begin{abstract}
    We prove that given a smooth projective orbifold curve $(C,\Delta)$ of general type, a (weaker) polynomial version of the $abc$ conjecture implies that Campana's Orbifold Mordell Conjecture holds for $(C,\Delta)$.
    This improves the known implication that the $abc$ conjecture implies Campana's Orbifold Mordell Conjecture \cite[\S 5]{Sme17}.
\end{abstract}

\author[S. van Schaick]{Si\`ena van Schaick}
\address{IMAPP Radboud University Nijmegen\\
    PO Box 9010 \\
    6500GL Nijmegen\\
    The Netherlands.}
\email{siena.vanschaick@ru.nl}

\makeatletter
\@namedef{subjclassname@2020}{
    \textup{2020} Mathematics Subject Classification}
\makeatother


\maketitle

\setcounter{section}{1}

It is known that the $abc$ conjecture implies Campana's Orbifold Mordell Conjecture \cite[\S 5]{Sme17}.
The latter conjecture states that all smooth projective orbifold curves of general type are \emph{Mordellic}, see \Cref{sec_om}.
We prove that given a smooth projective orbifold curve $(C,\Delta)$ of general type, a polynomial version of the $abc$ conjecture, see \Cref{sec_polyabc}, already suffices to guarantee that $(C,\Delta)$ is Mordellic.

\begin{theorem}\label{mainthm}
    Let $(C,\Delta)$ be a smooth projective orbifold curve of general type over a number field $K$. Let $f\colon C\rightarrow \mathbb{P}^1$ be a finite morphism  ramified only above $0,1$ and $\infty$ and such that $f^{-1}(\{0,1,\infty\})$ contains the support of $\Delta$. Define
    \[
        q := 1 - \frac{\left(2g(C) - 2 + \deg \Delta\right)}{\deg f},
    \]
    where $g(C)$ denotes the genus of $C$. Assume $abc(R)$ (\Cref{abcconj}) holds for some $R>1$ satisfying $Rq < 1$. Then $(C,\Delta)$ is Mordellic.
\end{theorem}

We note that $f$ as in \Cref{mainthm} always exists by Theorem 1.1 in \cite{SZ14}.

\Cref{mainthm} is a consequence of the proof given by Smeets in \cite[\S 5]{Sme17}, as we explain in \Cref{sec_proof}.
A special case of Smeets' result had already been established in \cite[Remarque~4.8]{Cam05}.
Smeets' argument builds on a suggestion of Abramovich \cite[\S 4.4]{Abr09} and adapts Elkies' proof \cite{Elk91} that the $abc$ conjecture implies the Mordell conjecture (now known as Faltings' theorem \cite{Fal83}).

We have the following immediate corollary of \Cref{mainthm}.

\begin{corollary}
    Let $K$ be a number field and let $M_K^{\textup{fin}}$ denote the set of all finite places of $K$. Suppose that $abc(R)$ is true for some $R>1$. Then for all integers $M>R$, the set of units $u \in O_K^{\times}$ such that $1-u$ is \emph{$M$-full}, i.e., the set
    \[
        \left\{ u \in O_K^{\times} \mid \text{for every }v\in M_K^{\textup{fin}} \text{ if }\textup{ord}_v(1-u)>0 \text{ then }\textup{ord}_v(1-u) \geq M\right\},
    \]
    is finite.
\end{corollary}

\begin{proof}
    \Cref{mainthm} implies that the orbifold curve $(\bbG_{m,K}, (1-1/M)[1]) = (\mathbb{P}^1_K, [0] + [\infty] + (1-1/M)[1])$ is Mordellic (take $f=\textup{id}$, then $q = 1/M$). This means that $\left(\bbG_{m,O_K}, (1-1/M)[1]\right)(O_K)$ is a finite set. This proves the corollary as $\left(\bbG_{m,O_K}, (1-1/M)[1]\right)(O_K)$ is precisely the set of units $u \in O_K^{\times}$ such that $1-u$ is $M$-full.
\end{proof}

A second corollary of \Cref{mainthm} is related to the \emph{Weakly Special Conjecture}, conjectured by Harris and Tschinkel following suggestions of Abramovich and Colliot-Thélène \cite[Conjecture~1.2]{HT00}.
Let $K$ be a number field, and let $X/K$ be a smooth projective variety.
The variety $X$ is called \emph{weakly special} if no finite étale cover of $X_{\overline{K}}$ admits a dominant rational map to a positive-dimensional smooth projective variety of general type.
The Weakly Special Conjecture states that if $X$ is weakly special, there exists a finite extension $L/K$ such that $X(L)$ is Zariski dense.
It has been shown that the $abc$ conjecture contradicts the Weakly Special Conjecture \cite{BCJP26}.
Combining \cite[Theorem~A]{Jav26} and \Cref{mainthm}, we find that any polynomial version of the $abc$ conjecture is enough to contradict the Weakly Special Conjecture.

\begin{corollary}
    Suppose there exists $R > 1$ such that $abc(R)$ is true. Then the Weakly Special Conjecture is false.
\end{corollary}

\begin{proof}
    By \cite[Theorem~A]{Jav26}, it suffices to show that there exists a smooth projective orbifold curve $(C,\Delta)$ with finite multiplicities and of general type and such that $g(C)\leq 1$, which is Mordellic.
    Let $m \in \bbZ$ be such that $3R < m$, then
    \[
        \left(\bbP^1, \left(1-\frac{1}{m}\right)\left([0] + [1] + [\infty]\right)\right)
    \]
    is such an orbifold curve, as it is Mordellic by \Cref{mainthm} (take $f=\textup{id}$, then $q=3/m$).
\end{proof}

\subsection{Orbifold Mordell}\label{sec_om}

An \emph{orbifold} (or \emph{Campana orbifold}, or \emph{C-pair}) is a pair $(X, \Delta)$ where $X$ is an integral locally factorial noetherian scheme, and
\[
    \Delta = \sum_{i} \left( 1 - \frac{1}{m_i} \right) \Delta_i
\]
a $\bbQ$-divisor on $X$, where each $\Delta_i$ is a prime divisor on $X$ and $m_i\in\bbZ_{\geq2}\cup\{\infty\}$.
(We take the convention that $\frac{1}{\infty} = 0$.) The number $m_i$ is called the \emph{multiplicity of $\Delta_i$}.

Let $T$ be an integral normal noetherian scheme and $(X,\Delta)$ an orbifold.
Write $\Delta = \sum_{i} ( 1 - 1/m_i) \Delta_i$.
An \emph{orbifold morphism} $f\colon T\rightarrow (X,\Delta)$ is a morphism of schemes $T\rightarrow X$ such that for every $i$, either $m_i\neq \infty$ and $f(T)\subseteq \textup{supp}\;\Delta_i$ or, for every irreducible component $E$ of the schemetheoretic inverse image~$f^{-1}(\Delta_i)$, the multiplicity of $E$ in $f^* \Delta_i$ is at least $m_i$.

Let $k$ be a field of characteristic 0. A \emph{smooth projective orbifold curve (over $k$)} is an orbifold $(C,\Delta)$ where~$C/k$ is a smooth projective geometrically integral curve.
We say that a smooth projective orbifold curve $(C,\Delta)$ is of \emph{general type} if $K_C + \Delta$ is a big divisor.
Equivalently, $\deg(K_C + \Delta) =  2g(C) - 2 + \deg \Delta >0$, where $g(C)$ is the genus of $C$.

Let $K$ be a number field and $(C,\Delta)$ a smooth projective orbifold curve over $K$.
Write $\Delta = {\sum_{i} ( 1 - 1/m_i) \Delta_i}$.
Then $(C,\Delta)$ is called \emph{Mordellic} if for every finite field extension $L/K$, every finite set $S$ of finite primes of~$L$ and every model $(\mathcal{C}, \sum_{i}( 1 - 1/m_i) \mathcal{D}_i)$ of $(C_L,\Delta_L)$ over $\mathcal{O}_{L,S}$ (that is, $\mathcal{C}$ is an integral locally factorial flat finite type separated $\mathcal{O}_{L,S}$-scheme, $\mathcal{D}_i$ is a divisor on $\mathcal{C}$, and there is an isomorphism $\varphi\colon\mathcal{C}_L \rightarrow C_L$ satisfying $\varphi(\mathcal{D}_{i,L}) = \Delta_{i,L}$), the set of orbifold morphisms $\spec \mathcal{O}_{L,S} \rightarrow (\mathcal{C}, \sum_{i} (1 - 1/m_i) \mathcal{D}_i)$ is finite.

Campana conjectured the following \cite[Conjecture~4.5 and Remarque~4.6]{Cam05}. The conjecture is also a special case of Conjecture 13.23 in \cite{Cam11}.

\begin{conjecture}[Campana's Orbifold Mordell Conjecture]\label{orbMordell}
    Let $(C, \Delta)$ be a smooth proper orbifold curve of general type over a number field $K$. Then $(C, \Delta)$ is Mordellic.
\end{conjecture}

If the genus of $C$ is at least $2$, \Cref{orbMordell} follows from Faltings' theorem \cite{Fal83}.

\subsection{Polynomial abc}\label{sec_polyabc}

Let $K$ be a number field, and $a,b,c \in K$ non-zero.
We denote by $M_K$ the set of all normalized places of $K$.
The \emph{height} of $a, b, c$ is given by
\[
    H(a,b,c) = \prod_{v\in M_K} \textup{max}(\norm{a}_v, \norm{b}_v, \norm{c}_v),
\]
and the \emph{conductor} of $a,b,c$ is given by
\[
    N(a,b,c) = \prod_{v\in I} N(v),
\]
where $I$ is the set of finite places of $K$ such that $\textup{max}(\norm{a}_v, \norm{b}_v, \norm{c}_v) > \textup{min}(\norm{a}_v, \norm{b}_v, \norm{c}_v)$, and $N(v)$ is the absolute norm of the prime ideal associated to the place $v$.

The \emph{$abc$ conjecture} (over number fields) \cite[p.84]{Voj87} states that for all non-zero $a,b,c\in K$ satisfying $a+b+c=0$ and for all $\varepsilon >0$, we have
\[
    H(a,b,c) \ll N(a,b,c)^{1+\varepsilon},
\]
where the constant implied by $\ll$ only depends on $K$ and $\varepsilon$.
Before the formulation of the $abc$ conjecture over number fields, Masser--Oesterlé formulated the $abc$ conjecture over $\bbQ$, see \cite{Oes88}.

\say{Polynomial $abc$} refers to a polynomial version of the $abc$ conjecture, where the conductor is replaced by a power of the conductor.

Fix $R\in\bbR_{> 1}$. The polynomial $abc$ conjecture with exponent $R$ is as follows.

\begin{conjecture}[$abc(R)$]\label{abcconj}
    Let $K$ be a number field and let $a,b,c \in K$ be non-zero such that $a + b + c = 0$. Then we have
    \[
        H(a,b,c) \ll N(a,b,c)^{R},
    \]
    where the constant implied by $\ll$ only depends on $K$.
\end{conjecture}

The (classical) $abc$-conjecture is precisely the statement that $abc(R)$ holds for all $R>1$.

The height $H(a,b,c)$ and the conductor $N(a,b,c)$ are scaling invariant, and therefore only depend on the ratio $r = -\frac{a}{b} \in \bbP^1(K)\setminus\{0,1,\infty\}$.
Hence, we write $H(r)$ and $N(r)$ in the sequel.
Furthermore, we can factor $N(r)$ as
\[
    N(r) = \prod_{v(r)>0} N(v) \cdot \prod_{v(r-1)>0} N(v) \cdot \prod_{v(\frac{1}{r}) > 0} N(v),
\]
where $v$ ranges over the set of finite places of $K$. We will write $N_0(r)$, $N_1(r)$ and $N_{\infty}(r)$ for these factors.

\subsection{\texorpdfstring{Proof of \Cref{mainthm}}{Proof of Theorem 1}}\label{sec_proof}

Let $L/K$ be a finite field extension, $S$ a finite set of finite primes of $L$ and $(\mathcal{C},\sum (1-1/m_i)\mathcal{D}_i)$ a model of $(C_L,\Delta_L)$ over $\mathcal{O}_{L,S}$.
For the purpose of this proof, we call the rational points $p\in C(L)$ which are the restrictions of orbifold morphisms $p\colon\spec \mathcal{O}_{L,S} \rightarrow (\mathcal{C},\sum (1-1/m_i)\mathcal{D}_i)$ \emph{orbifold rational points}.
This notion depends on the model, $L$ and $S$.
We prove that, assuming $abc(R)$ for some $R>1$ satisfying $Rq < 1$, the number of orbifold rational points of $C$ is finite.

Let $p \in C(L)$ be an orbifold rational point such that $f(p) \in \bbP^1\setminus\{0,1,\infty\}$.
We are going to prove the inequality
\begin{align}\label{eq}
    \log N(f(p)) < q \log H(f(p)) + O\left(\sqrt{\log H(f(p))} + 1\right),
\end{align}
with the constant implied by the $O$ independent of $p$.

Suppose for a moment that \ref{eq} is proven.
By $abc(R)$, we have an inequality
\[
    \frac{1}{R}\log H(f(p)) < \log(N(f(p))) + O(1).
\]
Since $1/R > q$, combining this inequality with \ref{eq} gives a contradiction for sufficiently large values of $H(f(p))$.
As the condition $f(p)\in \bbP^1\setminus\{0,1,\infty\}$ is satisfied by only finitely many orbifold rational points, we conclude that $H(f(p))$ is bounded for \emph{all} orbifold rational points $p$.
Hence, there exist only finitely many orbifold rational points by Northcott's theorem \cite[Theorem~1]{Nor50}.
In particular, it now suffices to prove \ref{eq} to prove the Theorem.

Smeets proves \ref{eq} in his proof that the $abc$ conjecture implies Campana's Orbifold Mordell Conjecture \cite[p.12]{Sme17}. (Smeets assumes that the multiplicities of $(C,\Delta)$ are finite, but this is not necessary for his proof.) For completeness sake, we include the proof of \ref{eq}.

Define a $\bbQ$-divisor on $C$ by
\[
    D_0 = \sum_{f(\delta)=0} \alpha_{\delta} \delta,
\]
with $\alpha_{\delta}=\frac{1}{m_j}$ if $\delta=\Delta_j$ for some $j$, and $\alpha_{\delta} = 1$ otherwise. Define $D_1$ and $D_{\infty}$ similarly.

Set $D := D_0 + D_1 + D_{\infty}$. A calculation with Riemann--Hurwitz applied to $f$ shows that
\[
    \deg D = \deg f - (2g(C) - 2 + \deg \Delta)
\]
Note that $q = \deg D/\deg f$.

In order to prove \ref{eq}, it suffices to prove
\begin{align}\label{eq2}
    \log N_0(f(p)) < \frac{\deg D_0}{\deg f} \log H(f(p)) + O\left(\sqrt{\log H(f(p))} + 1\right),
\end{align}
together with similar inequalities for $N_1(f(p))$ and $N_{\infty}(f(p))$.
Since the proof of all three of these inequalities is analogous, we only explain the proof of \ref{eq2}.

For every divisor $E$ on $C$, fix a logarithmic height function $h_{E}$ on $C(L)$, which is well-defined up to~$O(1)$. Let~$E_{0}$ be the zero divisor of $f$. Then
\begin{align}\label{eqH}
    \log H(f(p)) = h_{E_0}(p) + O(1).
\end{align}

After replacing $S$ by a finite extension, we may assume that $f$ extends to a morphism $\mathcal{C}\rightarrow\bbP^1_{O_{L,S}}$ which does not reduce to the constant zero function at any place not in $S$.
Suppose $v\notin S$ is a finite place of $L$ contributing to $N_0(f(p))$, i.e., $v(f(p)) > 0$.
The contribution of $v$ to $\log N_0(f(p))$ is exactly $\log N(v)$.
We are going to show that the contribution of $v$ to $h_{D_0}(p)$ is at least $\log N(v)$.

Consider the decomposition of $h_{D_0}$ into local heights associated to the prime divisors appearing in $D_0$, that is
\[
    h_{D_0}(p) = \sum_{f(\delta) = 0} \alpha_{\delta}h_{\delta}(p) + O(1) = \sum_{f(\delta) = 0} \alpha_{\delta} \sum_{w \in M_L} [L_w:\bbQ_w] \lambda_{\delta, w}(p)+ O(1).
\]
The divisor $D_0 = \sum_{f(\delta)=0} \alpha_{\delta}{\delta}$ on $C$ extends to a divisor $\overline{D_0} = \sum_{f(\delta)=0} \alpha_{\delta}\overline{\delta}$ on $\mathcal{C}$.
For a finite place $w\notin S$, the local height $\lambda_{\delta, w}(p)$ is the intersection multiplicity of $p\colon \spec \mathcal{O}_{L,S} \rightarrow \mathcal{C}$ and $\overline{\delta}$ in $\mathcal{C}$ above the prime $w$.

The inequality $v(f(p)) > 0$ implies that $p$ intersects $\overline{D_0}$ inside $\mathcal{C}$ above $v$.
Let us say $p$ intersects the component $\overline{\delta}$ of $\overline{D_0}$.
If $\delta$ is a component of the orbifold divisor, i.e., $\overline{\delta} = \mathcal{D}_i$ for some $i$ and $\alpha_{\delta} = 1/m_i$, the fact that $p$ is an orbifold morphism implies that the intersection multiplicity of $p$ and $\mathcal{D}_i$ above $v$ is at least $m_i$ (note that $m_i \neq \infty$, because if that were the case the section $p$ would not intersect $\mathcal{D}_i$).
As $[L_v:\bbQ_v] \geq \log N(v)$, we conclude that the contribution of $v$ to $h_{D_0}(p)$ is at least $\log N(v)$.

Since the contribution of any place to the height relative to an effective divisor is bounded below, we~obtain
\begin{align}\label{eqN}
    \log N_0(f(p)) < h_{D_0}(p) + O(1).
\end{align}

In view of \ref{eqH} and \ref{eqN}, it remains to relate $h_{E_0}$ and $h_{D_0}$. To that end, consider the divisor on $C$ given by
\[
    \mathfrak{D} := \deg E_0 \cdot D_0 - \deg D_0 \cdot E_0.
\]
This divisor has degree 0, so it follows from a theorem of Néron \cite[p.45]{Ser97} that
\[
    h_{\mathfrak{D}}(p) = O\left(\sqrt{\log H(f(p))} + 1\right).
\]
Note that $\deg E_0 = \deg f$, because $E_0$ is the zero divisor of $f$. Hence, rewriting the equation above shows
\[
    h_{D_0}(p) = \frac{\deg D_0}{\deg f}h_{E_0}(p) + O\left(\sqrt{\log H(f(p))} + 1\right).
\]
Combining this equation with \ref{eqH} and \ref{eqN}, we conclude that \ref{eq2} holds. This finishes the proof.

\subsection*{Acknowledgments}
I thank Ariyan Javanpeykar for his suggestions, support and feedback on an earlier version of this work. The author was supported by the Netherlands Organization for Scientific Research NWO, through grant OCENW.M.23.206.

\small

\bibliography{references.bib}

\bibliographystyle{amsalpha}

\end{document}